\documentclass[11pt,a4paper]{article}
\usepackage{amsmath,amssymb,amsthm}
\newcommand{\Q}{\mathbb Q}
\newcommand{\Z}{\mathbb Z}
\newcommand{\OO}{\mathcal O}
\newcommand{\T}{\mathcal T}
\newcommand{\ind}{\mathbf 1}
\DeclareMathOperator{\Gal}{Gal}
\DeclareMathOperator{\Pic}{Pic}
\DeclareMathOperator{\dens}{dens}
\newtheorem*{law}{Theorem G (General distribution)}
\newtheorem*{opt}{Theorem H (Optimal congruence prediction)}
\newtheorem*{classify}{Theorem I (Classification)}
\newtheorem*{exact}{Theorem J (Three optimal errors)}
\newtheorem*{criterion}{Proposition (A commutator criterion)}
\newtheorem*{exterior}{Proposition (Exterior-product criterion)}
\newtheorem*{seventeen}{Proposition (The exceptional pair at seventeen)}
\newtheorem{lemma}{Lemma}
\title{Congruence prediction for the squarefree self-quotient correction}
\author{Radu Gaba\\[.5em]
{\small ``Simion Stoilow'' Institute of Mathematics of the Romanian Academy}\\
{\small P.O. Box 1-764, RO-014700 Bucharest, Romania}\\[.3em]
{\small National University of Science and Technology Politehnica Bucharest}\\
{\small 313 Splaiul Independen\c{t}ei, RO-060042 Bucharest, Romania}\\[.3em]{\small\texttt{radu.gaba@imar.ro}}}
\date{}
\begin{document}
\maketitle
\begin{abstract}
For squarefree $m$ and a variable prime $q$, we study the correction
$C_m(q)$ that removes multiplicities in a class-number count of complex
elliptic curves with a cyclic self-quotient of degree $mq$.
We prove that a fixed congruence modulus determines this correction
for all sufficiently large primes precisely when $m\in\{1,2,3,5\}$.
For every $m$ we express the least possible error density as a sum
of conditional maxima over the abelianization of a ring class field
compositum. An exterior-product criterion detects dependencies among
the commutator coordinates. At $m=17$ two such coordinates are
constrained to a diagonal subgroup. The additional information
available modulo $16$ lowers the optimal error from
$15402440983/24461180928$ for the reduced genus data to
$14960314303/24461180928$.
\end{abstract}

\section{Introduction}
Let $s=mq>1$ be a squarefree integer with $q$ prime, and let $N_1(s)$ denote the number of complex isomorphism classes of elliptic curves $E$ admitting a cyclic subgroup $C\subset E$ of order $s$ such that $E/C\simeq E$. In \cite{Gaba26b} (building on the kernel-refined class-number framework of \cite{Gaba26a}), we expressed $N_1(mq)$ in closed form by subtracting an arithmetic multiplicity correction $C_m(q)$ from the weighted Kronecker--Hurwitz main terms:
\[
 N_1(mq)=\sum_{\substack{d\mid mq\\d>\sqrt{mq}}}d
 +\frac{h(-4mq)+h(-mq)+\ind_{\{mq=2\}}}{2}-C_m(q),
\]
where $h(D)$ denotes the proper class number of the imaginary quadratic order $\OO_D$ of discriminant $D<0$. Crucially, $C_m(q)$ is governed by a finite set $\T_m$ of order discriminants bounded by $|D|\le 4m^2-1$ depending solely on $m$. We put $h(D)=0$ when $D$ is not an order discriminant.

For small values of $m$, the correction $C_m(q)$ is governed by elementary congruence conditions: it vanishes identically for $m=1$, depends only on $q\bmod 105$ for $m=2$ \cite[Section~8.1]{Gaba26b}, and---as we show explicitly below---is determined modulo $3080$ for $m=3$ and by a finite modulus for $m=5$. By contrast, at $m=6$, the presence of the nonabelian Hilbert class field of $\Q(\sqrt{-23})$ (with Galois group $S_3$) prevents any fixed-modulus congruence rule from predicting even the parity $C_6(q)\bmod 2$ with error density smaller than $1/6$ \cite[Theorem~E]{Gaba26b}. This naturally raises the classification problem posed in \cite[Section~13]{Gaba26b}: \emph{for which positive squarefree integers $m$ is the full correction $C_m(q)$ eventually determined by congruences?}

Our principal result, Theorem~I, is the classification
\[
 C_m(q)\ \text{is eventually determined by congruences}
 \quad\Longleftrightarrow\quad m\in\{1,2,3,5\}.
\]
The obstruction for $m\ge6$ must survive addition of all the
class-number contributions. We isolate an order of discriminant
$t^2-4m^2$ and a two-dimensional character orthogonal to every
other summand. Theorems~G and~H give the distribution law and the
optimal error formula used in this argument. The latter applies to
any finite-valued function of the correction, including parity.

The examples distinguish two questions. For $m=6$, predicting
the full correction has error $151/512$, compared with $1/6$ for
parity. For $m=17$, even the full set of local genus signs in the
reduced calculation misses information available to a congruence
predictor. Section~\ref{sec:comm} gives the three exact errors of
Theorem~J. Section~\ref{sec:dep} identifies the commutator constraint
responsible for the second phenomenon and gives eight further
computations. Section~\ref{sec:checks} describes the numerical checks.
Throughout, optimal error means the minimum prime density of errors
over rules with one fixed modulus, which may depend on $m$.

The experimental investigation played an essential
role in the development of the results.
The initial computations suggested that the
commutator coordinates associated with the relevant
ring class fields could be treated independently
after conditioning on the genus data.
Further computations revealed an unexpected rank
deficiency at $m=17$, leading to the exterior-product
criterion developed in Section~8.
The resulting dependence admits a class-field-theoretic
interpretation and yields a strict improvement in
the optimal prediction error through additional
congruence information modulo $16$.

\section{The correction as a class function}\label{sec:classfunc}
Fix a positive squarefree integer $m$. Let $D<0$ run over quadratic order discriminants, $K_D=\Q(\sqrt D)$, $D=f_D^2d_D$ with $d_D$ fundamental, and $A_D=\Pic(\OO_D)$ of order $h(D)$. For $(f_D,m)=1$ let $L_{D,m}(a)$ count integral ideals of norm $m$ in class $a$. Set
\[
 b_D(a)=(L_{D,m}(a)-1)_+,\qquad
 \T_m=\{D:(f_D,m)=1,\ b_D\not\equiv0\}.
\]
Conjugation gives $b_D(a)=b_D(a^{-1})$. All densities are relative to rational primes. We work outside the finite set of primes dividing $m\prod_{D\in\T_m}D$. Thus the results concern eventual congruence determination. Finite exceptions can also be encoded by adjoining those primes to the modulus if rules on all residue classes are allowed.

For clarity, the bound in Theorem A of \cite{Gaba26b} follows by cancelling common factors of distinct equivalent ideals of norm $m$. Squarefreeness and factorization away from the conductor leave two conjugate coprime ideals $\mathfrak b,\bar{\mathfrak b}$ of norm $d>1$ dividing $m$. Their common class is self-inverse, so $\mathfrak b^2=(\gamma)$. The ideal is distinct from its conjugate, so $\gamma$ is neither real nor purely imaginary. Thus
\[
 \gamma=(v+u\sqrt D)/2,\quad vu\ne0,\qquad
 |D|u^2=4d^2-v^2,\qquad |D|\le4m^2-1 .
\]
In particular $\T_m$ is finite. For unramified $q\nmid m$ away from the excluded set, the correction in Theorem A of \cite{Gaba26b} is
\[
 C_m(q)=\sum_{\substack{D\in\T_m\\q\ {\rm split\ in}\ K_D}}
 h(D)b_D([\mathfrak q_D]),
\]
where $\mathfrak q_D$ is either prime above $q$. Indeed a principal product of norm $mq$ requires inverse classes at norms $m$ and $q$, and the two choices at a split prime give equal counts.

Write $H_D$ for the ring class field and $L_m$ for their compositum over $\T_m$ (empty compositum $\Q$). Put $G=\Gal(L_m/\Q)$ and $G'=[G,G]$. By ring class field theory \cite[Section 2]{Voight},
\[
 G_D=\Gal(H_D/\Q)=A_D\rtimes\langle\iota\rangle,
 \qquad \iota a\iota^{-1}=a^{-1}.
\]
For $\sigma\in G$ define
\[
 X_D(\sigma)=
 \begin{cases}
 h(D)b_D(\sigma|_{H_D}),&\sigma|_{K_D}=1,\\
 0,&\text{otherwise},
 \end{cases}
 \qquad X(\sigma)=\sum_{D\in\T_m}X_D(\sigma).
\]
Here the restriction in the first case is identified with its class by Artin reciprocity.

\begin{law}
The probability generating polynomial of $C_m$ is
\[
 P_m(z)=\sum_{j\ge0}\dens\{q:C_m(q)=j\}z^j
        =\frac1{|G|}\sum_{\sigma\in G}z^{X(\sigma)} .
\]
In particular $\mathbb E C_m=P_m'(1)=\tfrac12\sum_{D,a}b_D(a)$ and
$\operatorname{Var} C_m=P_m''(1)+P_m'(1)-P_m'(1)^2$.
\end{law}
\begin{proof}
The inversion symmetry makes every $X_D$ a class function. The split-prime formula says that $C_m(q)=X(\operatorname{Frob}_q)$. Apply Chebotarev to each level set. Uniform counting on $G$ projects to uniform counting on $G_D$, so the mean contribution is $h(D)\sum_a b_D(a)/(2h(D))$. The derivative formulas follow termwise.
\end{proof}
This is the explicit generating-function version of the argument of Theorem C in \cite{Gaba26b}. No product of marginal polynomials is presumed.

\section{Optimal prediction}\label{sec:optimal}
Let $Y=\psi\circ X$ where $\psi$ takes the finite range of $X$ into a finite set $S$. Use the identity for exact prediction or reduction modulo two for parity. For $M\ge1$ a rule is a map $r:(\Z/M\Z)^\times\to S$. Define $\epsilon(Y)$ as the infimum over $M,r$ of the density of primes with $r(q\bmod M)\ne\psi(C_m(q))$.
\begin{opt}
The infimum is attained and equals
\[
 \boxed{\displaystyle
 \epsilon(Y)=1-\frac{1}{|G|}
 \sum_{B\in G/G'}\max_{s\in S}\#\{\sigma\in B:Y(\sigma)=s\}.}
\]
In particular $C_m$ is eventually determined by congruences if and only if $X$ is constant on each coset of $G'$.
\end{opt}
\begin{proof}
Let $E=L_m^{G'}$ be the largest abelian subextension. By Kronecker--Weber choose $M_0$ with $E\subseteq\Q(\zeta_{M_0})$. Enlarge an arbitrary modulus to $N=\operatorname{lcm}(M,M_0)$ and put $F=\Q(\zeta_N)$. Every old rule pulls back to $N$. Since $F/\Q$ is abelian, $L_m\cap F=E$. Restriction identifies the group of $L_mF$ with all pairs $(\sigma,\tau)$ agreeing on $E$, by injectivity and the compositum degree formula.

Fixing a reduced residue modulo $N$ fixes $\tau$. The possible $\sigma$ form exactly one coset $B$ of $G'$. For each label, the corresponding pairs form a conjugation-stable set, since $\tau$ is in an abelian group and $Y$ is a class function. Chebotarev gives conditional probabilities by dividing the label counts by $|G'|$. Every coset occurs equally often. The best prediction in each coset is therefore a most frequent label. This gives the lower bound on error for all moduli. Already $M_0$ identifies the coset and attains that bound. If the bound is zero, the chosen label agrees at every unramified prime outside the finite exclusions.
\end{proof}

\section{A contribution which cannot cancel}\label{sec:classification}
\begin{classify}
For positive squarefree $m$, the full correction $C_m(q)$ is eventually determined by $q$ modulo a fixed integer if and only if
\[
                         m\in\{1,2,3,5\}.
\]
\end{classify}
The proof must exclude cancellation among nonabelian contributions. A nonabelian field in the compositum alone would not suffice.

\begin{lemma}
For squarefree $m\ge6$ put
\[
 t=\begin{cases}1&5\mid m,\\5&5\nmid m,\end{cases}
 \qquad D=t^2-4m^2 .
\]
Then $D\in\T_m$, $b_D$ is the indicator of one self-inverse class $a_0$, and $A_D$ has exponent greater than two. No other order in $\T_m$ in the same quadratic field has conductor at least $f_D$.
\end{lemma}
\begin{proof}
We have $(t,m)=1$, $D\equiv1\bmod4$, and $|D|\ge119$ with $|D|>m^2$. The element $\alpha=(t+\sqrt D)/2$ generates the order and has norm $m^2$. Every prime dividing $m$ is prime to $D$ and splits, since the polynomial $T^2-tT+m^2$ has distinct roots $0,t$ modulo that prime. The ideals $(\alpha)$ and $(\bar\alpha)$ are coprime, since a common prime would lie over a divisor of both $m$ and $t$. Comparing their product with $(m)^2$ gives $(\alpha)=\mathfrak b^2$ for an ideal of norm $m$. Thus $\mathfrak b,\bar{\mathfrak b}$ are distinct equivalent ideals.

Apply the cancellation argument of Section~\ref{sec:classfunc} to any pair of equivalent distinct ideals. A proper divisor $d$ of $m$ is at most $m/2$, contrary to $|D|\le4d^2-1$. Hence $d=m$ and the original pair had no common factors. Since $|D|>m^2$, the norm equation forces $|u|=1$ and $|v|=t$. Thus the square ideal is $(\alpha)$ or $(\bar\alpha)$, and uniqueness of ideal factorization gives exactly the pair already found. In particular no class occurs three times.

Modulo five, $D$ is either $1$ or $-4m^2\equiv m^2\ne0$. Thus five splits away from the conductor. If a prime $\mathfrak p$ above five had self-inverse class, then $\mathfrak p^2$ would have a generator of norm $25$. Such a generator cannot be an integer since $(5)=\mathfrak p\bar{\mathfrak p}$, and a nonreal element has norm at least $|D|/4>25$. This proves the exponent assertion. Also $K_D$ is neither $\Q(i)$ (odd discriminant) nor $\Q(\sqrt{-3})$ (five is inert there).

Write $D=df^2$ with $d$ fundamental. The next possible absolute discriminant in the same field exceeds $|D|$ by
\[
 |d|(2f+1)=2\sqrt{|d||D|}+|d|>24.
\]
But $4m^2-1-|D|=t^2-1\le24$. The bound in Section~\ref{sec:classfunc} proves the last assertion.
\end{proof}

\begin{lemma}
For this $D=df^2$, there is a character $\chi$ of $A_D$ with $\chi^2\ne1$ which does not factor through the class group of any proper divisor of the conductor $f$.
\end{lemma}
\begin{proof}
Write $A(f)=A_D$. If $f=1$, the exponent assertion and finite abelian duality suffice. Otherwise $f$ is odd and the maximal order has units $\{\pm1\}$. The standard exact sequence \cite[Lemma 2.13]{Voight} gives
\[
 1\longrightarrow\prod_{\ell^e\Vert f}U_{\ell,e}
 \longrightarrow A(f)\longrightarrow A(1)\longrightarrow1,
 \quad
 U_{\ell,e}=\frac{(\OO_K/\ell^e\OO_K)^\times}
                  {(\Z/\ell^e\Z)^\times}.
\]
The units contribute no further quotient. By naturality and the Chinese remainder theorem the kernels $B_\ell=\ker(A(f)\to A(f/\ell))$ lie in separate local factors and form an internal direct product. They are the kernels of reduction by one power, taking $U_{\ell,0}=1$. Reduction of units is surjective, and
\[
 |B_\ell|=\begin{cases}
 \ell-(d/\ell),&e=1,\\
 \ell,&e>1 ,
 \end{cases}
\]
by the order formula in the same reference. Each size is at least two, and only $\ell=3$ can give size two.

Let $B=\prod B_\ell$. Every character of $B$ extends to $A(f)$ by finite abelian duality. Call a character admissible if its restriction is nontrivial on every $B_\ell$. These are exactly the characters not factoring through a smaller conductor dividing $f$. We show they generate the entire dual group.

Their restrictions run over all tuples with no trivial coordinate. For any coordinate group of size greater than two, each element $c$ of its dual is a quotient of two nonidentity elements: choose $v\ne1,c^{-1}$ and use $(cv)/v$. Keeping the other entries equal gives every character supported on this single coordinate. If one factor has size two, any admissible tuple supplies its unique nonidentity character after removal of all other coordinates. Thus the restrictions generate the dual of $B$. The kernel of restriction is also generated, since multiplying a fixed admissible extension by a character trivial on $B$ preserves admissibility. This proves generation. If all admissible characters had order at most two then the entire dual would have exponent at most two, contradicting Lemma 1.
\end{proof}

\begin{lemma}
The irreducible character $\theta=\operatorname{Ind}_{A_D}^{G_D}\chi$, inflated to $G$, does not factor through $G_{D'}$ for any other $D'\in\T_m$.
\end{lemma}
\begin{proof}
On $A_D$ the representation is diagonal with characters $\chi,\chi^{-1}$, and complex conjugation interchanges the two lines. Since they are distinct the representation is irreducible. The image is a dihedral group with cyclic rotation subgroup of order $\operatorname{ord}\chi>2$. Its inverse image in $G$ is precisely $\Gal(L_m/K_D)$.

If the representation factored through $G_{D'}$, the image of $A_{D'}$ would be abelian and would contain every element of order greater than two, because every element outside $A_{D'}$ is an involution. In particular it contains a generator of the rotation subgroup. No reflection commutes with that generator, so this abelian image is exactly the rotation subgroup. Its inverse image in $G$ is then $\Gal(L_m/K_{D'})$, since the image is nonabelian and $A_{D'}$ has index two. Hence $K_{D'}=K_D$.

Write $f'=f_{D'}$. Lemma 1 gives $f'<f$. The fixed field of the kernel of the representation would lie in both ring class fields, hence in the ring class field of conductor $\gcd(f,f')$ by \cite[Corollary 2.3]{Voight}. Restriction over $K_D$ would force $\chi$ to factor through this proper divisor of $f$, contrary to Lemma 2.
\end{proof}

\begin{proof}[Proof of Theorem I for $m\ge6$]
Use the normalized inner product of class functions on $G$. For $D'\ne D$, the function $X_{D'}$ is inflated from $G_{D'}$. It is orthogonal to $\theta$ by Lemma 3, since irreducible characters of a quotient inflate to irreducible characters. For the selected order, Lemma 1 gives
\[
 \langle X,\theta\rangle_G
 =\langle X_D,\theta\rangle_G
 =\frac{h(D)}{2h(D)}
  \overline{\chi(a_0)+\chi(a_0)^{-1}}
 =\chi(a_0)\in\{1,-1\}.
\]
Every function on $G/G'$ is a linear combination of one-dimensional characters. It cannot have this nonzero inner product with an irreducible character of degree two. Theorem H now proves the claim.
\end{proof}

In fact let $U_m=\sum_{D\in\T_m} h(D)\max_a b_D(a)$. An optimal full predictor $r$ on $G/G'$ takes values in $[0,U_m]$. Since $|\theta|\le2$, we obtain
\[
 1=|\langle X-r,\theta\rangle_G|
 \le2U_m\,\epsilon(X),\qquad \epsilon(X)\ge\frac1{2U_m}.
\]
This bound concerns the full value. Reduction modulo two may destroy the obstruction.

\section{Small parameters and explicit errors}\label{sec:small}
\begin{proof}[Completion of Theorem I]
For $m=1$ the correction is zero. For $m=2,3,5$ the complete lists are as follows. Entries are absolute discriminants.
\begin{center}
\begin{tabular}{c|l|l|l}
$m$&$h=1$&$h=2$&$h=4$\\ \hline
2&7&15&\\
3&8,11&20,32,35&\\
5&4,11,16,19&24,36,51,64,91,99&84,96
\end{tabular}
\end{center}
Here is a finite verification. For each prime $p=m$ scan $3\le |D|<4p^2$, keeping $D\equiv0,1\bmod4$, $p\nmid f_D$. A repeated class requires splitting and the two norm-$p$ ideals then have inverse classes. Equivalently a primitive reduced form of discriminant $D$ represents $p$ with multiplicity two after dividing the number of representations by the unit count. To enumerate forms use
\[
 1\le a\le\sqrt{|D|/3},\quad -a<b\le a,\quad
 c=(b^2-D)/(4a)\in\Z,\quad c\ge a,
\]
with $\gcd(a,b,c)=1$ and $b\ge0$ if $a=c$. For $[a,b,c]$ test $(2ax+by)^2+|D|y^2=4ap$. The norm identity on the corresponding ideal identifies the representations modulo units with norm-$p$ ideals of the inverse class. For these three primes one can alternatively enumerate $[p,b,(b^2-D)/(4p)]$ for $b$ modulo $2p$ and reduce.

The only order-four class groups in the table have reduced forms
\[
\begin{array}{c|llll}
 -84 &[1,0,21]&[2,2,11]&[3,0,7]&[5,4,5]\\
 -96 &[1,0,24]&[3,0,8]&[4,4,7]&[5,2,5].
\end{array}
\]
Each form is equivalent to its inverse by the boundary convention or $b=0$. Thus every class group in the table has exponent dividing two. Inversion is trivial, each ring class field is abelian over $\Q$, and so is their compositum. Theorem H completes the proof.
\end{proof}

For example, for $m=3$ write $(a/q)$ for the Legendre symbol and let $q>11$. The table gives
\[
\begin{aligned}
 C_3(q)={}&\ind_{\{(-8/q)=1\}}+\ind_{\{(-11/q)=1\}}\\
 &+2\ind_{\{q\equiv3\bmod8\}}
  +2\ind_{\{q\bmod20\in\{3,7\}\}}\\
 &+2\ind_{\{(-35/q)=1,\ (5/q)=-1\}} .
\end{aligned}
\]
Indeed the repeated forms for $-32,-20,-35$ are $[3,2,3],[2,2,3],[3,1,3]$. At $-32$ the principal form $[1,0,8]$ represents odd primes congruent to one modulo eight, and the repeated form gives three modulo eight by considering the even coordinate. At $-20,-35$ the principal forms reduce to squares modulo five and the repeated forms to nonsquare multiples of squares. Restricting to split primes selects the stated conditions. Thus $3080=\operatorname{lcm}(8,11,20,35)$ is a sufficient modulus.

For $m=7$ only $D=-171$ has a class group of exponent exceeding two. To check this with the preceding enumeration the absolute discriminants by class number are
\[
\begin{array}{c|l}
1&3,12,19,27\\
2&20,24,40,48,52,75,115,187\\
4&96,132,160,171,180,192,195 .
\end{array}
\]
In the last row only $-171$ has reduced forms with $0<|b|<a<c$, namely $[5,\pm3,9]$. Its group is cyclic of order four and the repeated class is $[7,5,7]$. The commutator of its generalized dihedral group is the subgroup of squares, of size two. The projection of $G'$ onto this subgroup is onto because commutators commute with taking surjective images. One of the four abelian cosets in this quotient contains the target and there the two outcomes have equal probability. All other terms are determined on every abelian coset of $G$. Consequently the exact optimal error is $(1/4)(1/2)=1/8$.

\section{Full prediction at six}\label{sec:six}
We give the calculation to distinguish optimal prediction of the entire integer from prediction of parity. At $m=6$, enumeration gives the following repeated forms, each of multiplicity two, with no other repetitions.
\[
\begin{array}{r|rrrrrrr}
D&-8&-15&-20&-23&-95&-119&-143\\ \hline
h(D)&1&2&2&3&8&10&10\\
{[a,b,c]}&[1,0,2]&[1,1,4]&[1,0,5]&[1,1,6]&[5,5,6]&[6,5,6]&[6,1,6]
\end{array}
\]
Write $I_D$ for representation by the displayed form at unramified primes. These classes are self-inverse, so each event selects one central element in $G_D$. The first three fields have compositum
$L=\Q(\sqrt{-2},\sqrt{-3},i,\sqrt5)$ of degree $16$. Put $F=\Q(\sqrt5)$. The maximal abelian subfield of $H_{-95}$ is $F(\sqrt{-19})$ by genus theory \cite[Section 2]{Voight}, so $L\cap H_{-95}=F$ by ramification at $19$. The remaining fields at $-23,-119,-143$ are successively disjoint from the entire preceding compositum because their finite ramification sets are contained in $\{23\},\{7,17\},\{11,13\}$. An intersection would be unramified at every finite prime, hence trivial by Minkowski. Thus the group is the product of the compatible pairs over $F$ with the three remaining groups.

For the compatible pairs, the first coordinate in $\Gal(L/\Q)$ is abelian, and projection to $G_{-95}$ is surjective. Thus the commutator of the pair group is exactly $\{1\}\times G_{-95}'$. The remaining three factors contribute their own commutators independently. Since $G_D'=A_D^2$, genus theory gives
\[
\begin{array}{r|rrrr}
 D&-95&-23&-119&-143\\\hline
 |G_D|&16&6&20&20\\
 |G_D'|&4&3&5&5
\end{array}
\]
(the first, third and fourth discriminants have two prime discriminant factors and $-23$ has one). Thus $|G'|=300$ and there are $1024$ abelian cosets.

On each such coset the first three contributions have a known sum
$B=I_{-8}+2I_{-15}+2I_{-20}$. The other four events are conditionally independent. Each is either impossible or selects one of the $4,3,5,5$ lifts respectively. To see the most likely total, put $U=8I_{-95}+3I_{-23}$ and $V=10(I_{-119}+I_{-143})$. The possible values $0,3,8,11$ of $U$ are distinct modulo ten. Hence $U+V$ determines $U,V$. The most likely $U$ is zero. If both ten-weight events are possible the probabilities for $V=0,10,20$ are $16/25,8/25,1/25$, and zero also wins with fewer eligible events. Therefore $B$ is a most frequent answer on every coset.

The four uncertain indicators are independent of one another before conditioning, by the product decomposition above. Their respective unconditional probabilities are $1/16,1/6,1/20,1/20$. Hence
\[
 \boxed{\epsilon(C_6)=1-\frac{15}{16}\frac56
                     \left(\frac{19}{20}\right)^2=\frac{151}{512}.}
\]
The rule $B$ uses only residues modulo $120$, by the three quadratic or biquadratic field descriptions. For parity only the uncertain $-23$ term matters, so the error is $1/6$ as in Theorem E of \cite{Gaba26b}.

\section{Commutator coordinates and three exact errors}\label{sec:comm}
Put $\epsilon_m=\epsilon(X)$ for full prediction at parameter $m$.
\begin{exact}
We have
\[
 \epsilon_{10}=\frac{10105}{28672},\quad
 \epsilon_{14}=\frac{6639923}{14680064},\quad
 \epsilon_{15}=\frac{523461083963}{849346560000}.
\]
\end{exact}
We first give the group-theoretic criterion and then the finite certificates
for the calculation. Throughout this section $d_D$ denotes the fundamental
discriminant of $K_D$. For a finite list of orders indexed by $D$, put
$n_D=|A_D^2|$ and let $\Gamma$ be the Galois group of the compositum
of their ring class fields over $\Q$.

\begin{criterion}
Suppose that, for every odd prime $\ell$, the fields $K_D$ with
$\ell\mid n_D$ are pairwise distinct. Let $J$ consist of the indices with
$n_D$ even. Suppose that the square classes of $d_D$ for $D\in J$
are linearly independent over $\mathbb F_2$. Assume there is a prime
$p$ unramified in the compositum, split in every $K_D$ for $D\in J$,
such that the class $a_D$ of either prime above $p$ satisfies
$a_D^{n_D}\ne1$ for each such $D$. Then
$\Gamma'=\prod_D A_D^2$ under restriction.
\end{criterion}
\begin{proof}
Restriction embeds $\Gamma'$ in this product and maps onto each
factor, since restriction from $\Gamma$ is surjective on each local
group. A subgroup of a finite abelian group $B$ is all of $B$ if
it surjects onto $B/B^\ell$ for every prime $\ell$ dividing $|B|$.
Indeed a proper subgroup is contained in a subgroup of prime index.

For an odd prime $\ell$, conjugation acts on each such factor by the quadratic
character of $d_D$. The relevant $d_D$ are distinct by hypothesis. The action factors through an
elementary abelian two-group. Averaging the action against each sign
character, dividing by the order of this two-group in $\mathbb F_\ell$,
projects onto each individual factor. Surjectivity follows.

For the prime two, fix a Frobenius element $x$ at $p$.
In each coordinate in $J$ it is a rotation $a_D$ up to inversion.
The element $a_D^2$ belongs to $A_D^2$ and its order divides $n_D$
but does not divide $n_D/2$. Consequently it generates the entire
Sylow two-subgroup after projection to that subgroup, and
$A_D^2/A_D^4$ has order two.
For any $y\in\Gamma$, the commutator $xyx^{-1}y^{-1}$ in this
coordinate is trivial if $y$ fixes $K_D$, and is $a_D^{\pm2}$
otherwise. Independence of the square classes makes every pattern of
restrictions possible, by restriction to the multiquadratic compositum.
This proves surjectivity modulo squares and completes the proof.
\end{proof}

\begin{proof}[Proof of Theorem~J]
\par\smallskip\noindent\textit{Reduction of the field list.}
The Python program enumerates primitive reduced forms for $0<-D<4m^2$
with conductor prime to $m$. It counts representations of $m$ divided
by the number of units. Retain orders with a repeated class.
A summand whose class group has exponent dividing two is predictable
by congruences, since its ring class field is abelian over the rationals.
Adding or removing such a function preserves the optimum by passing
to a common modulus. The inverse of a reduced form changes the sign
of its middle coefficient, subject to reduction on the boundary.
This gives the test used to discard these orders.

Within each quadratic field retain the maximal conductors under divisibility,
adding the contributions of lower orders by restriction. The lists below
use absolute discriminants. Parentheses after a number give all the lower
orders assigned to it.
\begin{align*}
10:\ &399,391,351(39),319,279(31),231,111,\\
14:\ &783(87),775(31),759,703,663,615,559,495(55),\\
    &423(47),255,159,\\
15:\ &899,896(224,56),884,851,836,779,731,704(176,44),\\
    &644,611,539,416(104),371,116,59.
\end{align*}
In particular the fields for $-704$ and $-539$ have the same quadratic
base but incomparable conductors. The argument below permits this.
For $D=u^2 E$, a prime representative $[p,b,*]$ upstairs restricts
to $[p,t,*]$ downstairs with $ut\equiv b\pmod p$ and
$t\equiv E\pmod2$. This follows by extending the prime ideal to the
larger order. The Python code uses odd $p\nmid D$ throughout.

\par\smallskip\noindent\textit{Quadratic data.}
Write $H_D$ for a retained ring class field and $d_D$ for the fundamental
discriminant of its base. Its group over the rationals is
$A_D\rtimes\langle c\rangle$ with inversion action and derived
group $A_D^2$. For each fundamental discriminant $e\ne1$ dividing
$D$ with $D/e\equiv0,1\pmod4$, use the character $(e/p)$.
Here the quotient may equal one. The Python program checks that each
character is constant on the prime values of each form away from
$2D$. For an odd prime dividing $e$, the form modulo that prime has
rank one, and for the $2$-part the program checks all pairs modulo eight.
In particular primes splitting completely in $H_D$ have sign $+1$
since the principal form represents one. By Chebotarev this places
$\mathbb Q(\sqrt e)$ inside $H_D$. The computed number of distinct
sign vectors on rotations is $|A_D|/|A_D^2|$, and $d_D$ distinguishes
rotations from reflections. Thus these characters exhaust the local
abelian quotient. Shared quadratic fields are accounted for by working
in the single vector space of square classes over $\mathbb F_2$,
using the sign and prime valuations modulo two as coordinates.

\par\smallskip\noindent\textit{Finite certificates.}
The following entries give $p$, the ordered list of $|D|$ for $D\in J$,
and the leading coefficients of the reduced forms of $a_D^{n_D}$.
\[
\begin{array}{c|c|l|l}
m&p& |D| & \text{leading coefficients}\\\hline
6&3&95&5\\
10&5&399,351,279,111&7,10,9,3\\
14&7&775,759,663,559,495&14,3,13,13,9\\
15&3&896,884,731,644,539,371&4,13,15,2,11,7
\end{array}
\]
To reproduce a column, lift a root $b^2\equiv D\bmod 4p$ successively
to a root modulo $4p^{n_D}$, keeping the initial root modulo $2p$.
Reduce $[p^{n_D},b,(b^2-D)/(4p^{n_D})]$. This represents the prime
power class since the corresponding ideal has norm $p^{n_D}$ and
is supported at just one of the two primes. None of the leading
coefficients is one. Independence can be checked by forming a matrix
with entries $(1-(d_D/q))/2$ in $\mathbb F_2$ for the following row
primes $q$, with columns in the indicated order.
\[
\begin{array}{c|l|c|r|r}
m&q&\text{rank}&r&N\\\hline
6&29&1&7&300\\
10&41,43,47,53&4&10&60480\\
14&59,61,67,71,79&5&14&108864000\\
15&61,67,71,79,83,97&6&16&2177280000
\end{array}
\]
Here $r$ is the rank of the full quadratic data and $N=\prod_D n_D$
over retained fields. For odd primes the only repeated base among
retained fields in a single row occurs at $m=15$ for $-704,-539$,
where $n_D=3,4$ respectively. Thus the criterion applies.
The row for six uses $-143,-119,-95,-23$ and provides a check
against Section~\ref{sec:six}.

\par\smallskip\noindent\textit{Counting the errors.}
The kernel of the simultaneous restriction to the local genus
fields is $\Gamma\cap\prod_D A_D^2=\Gamma'$. Their compositum
is therefore the maximal abelian subfield. Theorem~H applies to
the reduced sum since the omitted translation is predictable.

For each of the $2^r$ sign assignments $b$, form a polynomial for each
retained field. In the inert case it is the constant $|A_D^2|$.
Otherwise sum $z^{v(a)}$ over classes with the specified signs, where
$v(a)$ includes all nested contributions. Multiply these polynomials
to obtain $P_b$. The product assertion ensures that each coefficient
counts exactly the compatible lifts. Hence
\[
 \varepsilon_m=\frac{\sum_b(N-\max_j[z^j]P_b)}{2^r N}.
\]
The Python computation checks each convolution by evaluation at $N+1$,
where all coefficients are digits. The integer counts are
\[
\begin{array}{c|r|r}
m&2^rN&\text{errors}\\\hline
6&38400&11325\\
10&61931520&21826800\\
14&1783627776000&806750644500\\
15&142690222080000&87941462105784
\end{array}
\]
The first row omits predictable translations and thus divides both
original counts by eight. It gives $151/512$ as expected.

\end{proof}

\section{Dependent commutator coordinates and further examples}\label{sec:dep}
\subsection{Reduction to common conductors}
One may add fields to a finite Galois model without changing the
optimum for an inflated class function. A surjection of groups maps
the derived group onto the derived group. It therefore takes each
commutator coset uniformly onto its image, with the same number
of cosets over each image. Theorem~H gives the assertion.

As in Section~\ref{sec:comm}, we subtract the predictable summands
and evaluate each remaining order once, by restriction. We call
this the reduced calculation. Given several conductors over one
quadratic base, we may pass to the ring class field of their least
common multiple. This is especially helpful if lower orders occur
in more than one tower. Here are the auxiliary fields used below,
indexed by absolute discriminant. An auxiliary field has no
additional weight of its own.
\[
\begin{array}{c|l|r}
m&\text{indices combined}&\text{auxiliary index}\\\hline
21&1700,1088&27200\\
22&1911,975&47775\\
22&1575,567&14175\\
26&2695,495&24255
\end{array}
\]
At $17$ and $19$ we retain incomparable conductors separately.
In the following criterion the list refers to the fields retained
after these choices.

\subsection{An exterior-product test}
Let $V$ be the space of rational square classes defining the
compositum of the local genus fields. Use additive notation over
$\mathbb F_2$, identifying $V$ with the span of the inflated
quadratic characters of all local groups. Write $\delta_D=[d_D]$
for the character of the quadratic base. Set
\[
 B=\prod_D A_D^2,\qquad
 W_D=\operatorname{Hom}(A_D^2/A_D^4,\mathbb F_2).
\]
The group $\Gamma$ is as in Section~\ref{sec:comm}. In particular
$\Gamma'\subseteq B$ under restriction. For $\lambda\in W_D$,
extend $a\mapsto\lambda(a^2)$ to a binary character $e_\lambda$
of the local generalized dihedral group. This is possible since
inversion preserves binary characters, and the two extensions differ
by $\delta_D$. Thus the linear map
\[
 T:\bigoplus_D W_D\longrightarrow\bigwedge\nolimits^2 V,\qquad
 (\lambda_D)_D\longmapsto
 \sum_D\delta_D\wedge e_{\lambda_D}
\]
is independent of the choices.

\begin{exterior}
The image of $\Gamma'$ in $B/B^2$ has dimension $\operatorname{rank}T$.
If for each odd prime $\ell$ the quadratic bases with $\ell\mid n_D$
are pairwise distinct, then $\Gamma'=B$ if and only if $T$ is injective.
\end{exterior}
\begin{proof}
Write the two local images of $x,y\in\Gamma$ as
$a\iota^u,b\iota^v$ with $u,v\in\{0,1\}$. Their commutator
$xyx^{-1}y^{-1}$ has local rotation $a^{2v}b^{-2u}$.
Its evaluation under $\lambda$ equals
\[
 \delta_D(y)e_\lambda(x)+\delta_D(x)e_\lambda(y).
\]
The two contributions involving $e_\lambda(\iota)$ cancel.
The map $\Gamma\to V^\vee$ is onto, by restriction to the
multiquadratic compositum. Consequently a tuple of linear forms
annihilates the image of every commutator precisely when the
corresponding alternating form on $V^\vee$ vanishes. Since
commutators generate $\Gamma'$, the annihilator of its image in
$B/B^2$ is $\ker T$. Duality proves the rank formula.
Under the stated odd-prime hypothesis, projection onto each
odd-primary component is simultaneously surjective by the sign
projectors in Section~\ref{sec:comm}. The finite abelian
surjectivity test used there now proves the equivalence.
\end{proof}

Computationally, the pullbacks of $W_D$ are exactly the binary
characters of $A_D$ trivial on $A_D[2]$, by the first isomorphism
theorem for squaring. To test this condition on forms, lift a prime
representative $[p,b,*]$ to a root modulo $4p^2$ congruent to $b$
modulo $2p$ and reduce the resulting form of leading coefficient
$p^2$. The principal result identifies an element of $A_D[2]$.
In a basis of square classes, the coordinates of a wedge are the
two-by-two minors of the two character rows.

\subsection{The exceptional dependence at $m=17$}
\begin{seventeen}
For the reduced model at $17$, the derived group is the full product
of the local square subgroups subject to one diagonal constraint
between $-256$ and $-1152$. If $F$ denotes the compositum of the
retained genus fields, the maximal abelian field of this model is
$F\Q(\zeta_{16})$, of degree two over $F$.
\end{seventeen}
\begin{proof}
The reduced forms at $-256$ are $[1,0,64],[4,4,17],[5,\pm2,13]$.
At $-128$ they are $[1,0,32],[4,4,9],[3,\pm2,11]$.
Both groups are cyclic of order four, and both genus fields are
$F_0=\Q(i,\sqrt2)$. At $-1152$ the forms are
\[
 [1,0,288], [4,4,73], [9,0,32], [17,2,17],
 [11,\pm6,27], [16,\pm8,19].
\]
The square subgroup has order two and restriction to $-128$
maps it isomorphically onto the square subgroup there, since the
conductors over $\Q(\sqrt{-2})$ are $12$ and $4$.
For the two cyclic groups of order four the nonzero wedges are
both $[-1]\wedge[2]$, since the two base characters are $[-1]$
and $[-2]$ and both pairs span the square classes of $F_0$.
This gives the same relation at $-256,-1152$.

Here is a rank certificate. For the ten even coordinates the table
gives the character $e$ and a selected column of $[d_D]\wedge[e]$.
Each $e$ is trivial on the ambiguous form classes, which can be
checked by evaluating it on an odd represented integer prime to $D$
for each reduced form with $b=0$, $|b|=a$ or $a=c$. The local
order $n_D$ is two in all ten rows.
\[
\begin{array}{r|r|r|c}
 D&d_D&e&\text{column}\\\hline
 -1140&-1140&-15&(3,19)\\
 -1131&-1131&13&(13,29)\\
 -1056&-264&33&(2,11)\\
 -1035&-115&-15&(3,23)\\
 -987&-987&21&(3,47)\\
 -900&-4&-15&(-1,3)\\
 -832&-52&13&(-1,13)\\
 -580&-580&145&(-1,29)\\
 -1152&-8&-4&(-1,2)\\
 -256&-4&8&(-1,2)
\end{array}
\]
The column $(u,v)$ refers to the basis element $[u]\wedge[v]$
in the ambient square-class space on the sign and rational primes.
The first nine rows on the first nine selected columns form an
upper triangular matrix with diagonal entries one. The last row
duplicates the preceding wedge. The six remaining coordinates have
$n_D=3$ with distinct base discriminants
$-1147,-123,-43,-19,-84,-59$.
The rank is therefore nine out of ten, so the image
modulo $B^2$ is exactly the hyperplane defined by equality in
these two coordinates. Let $B_*$ denote the constrained product.
Both constrained factors have order two, whence $B_*^2=B^2$.
Thus $\Gamma'$ maps onto $B_*/B_*^2$, not merely onto each
coordinate. The odd-prime condition holds, so $\Gamma'=B_*$.

For an independent identification of the extra abelian information,
consider $M=H_{-256}H_{-128}$. These two dihedral extensions of
degree eight are distinct. Their cyclic rotation subgroups of order
four are unique and have different quadratic fixed fields.
Their intersection is exactly $F_0$, since it contains that field
of degree four. Thus $[M:\Q]=16$ and the group over $F_0$ is
the product of the two order-two square groups. The wedge calculation
for this pair gives a diagonal derived subgroup of order two.
Its abelian field therefore has degree eight. It is unramified
outside two and has exponent dividing four. By Kronecker--Weber
it lies in a cyclotomic field of two-power conductor (the odd
inertia factors act trivially). For $a\ge4$ the maximal quotient of
$(\Z/2^a\Z)^\times$ of exponent dividing four is obtained by
reduction modulo $16$, since the group is $C_2\times C_{2^{a-2}}$.
Hence this abelian field is exactly $\Q(\zeta_{16})$.
It is not multiquadratic. Its intersection with $F$ is $F_0$,
the maximal multiquadratic subfield. Finally the kernel of restriction
to $F$ is contained in $B$, and $[B:B_*]=2$. This gives the matching
upper bound on the abelian degree over $F$.
\end{proof}

Fix the genus signs. The two local lists of contributions, including
lower orders, have length two. Write them as $(a_0,a_1),(b_0,b_1)$
in arbitrary orders. The two equally frequent abelian refinements
give the two polynomials
\[
 \sum_{i=0}^1 z^{a_i+b_{(i+j)\bmod2}},\qquad j=0,1.
\]
The order of these refinements is immaterial. Multiply each polynomial
by the product of the remaining factors before maximizing. For a
direct check, enumerate all $2^{16}$ assignments on a basis of $F$.
Each refinement has $373248$ lifts. The sum of the two maxima,
aggregated over assignments, is $19001733250$; pooling the two
histograms before maximizing gives $18117479890$.
The first operation improves the count on $13838$ assignments.
With common denominator $48922361856$, the resulting error densities are
\[
 \epsilon_{17}=\frac{14960314303}{24461180928},\qquad
 \epsilon_{17}^{\rm genus}=\frac{15402440983}{24461180928}.
\]
The latter compares predictors using only $F$ for the reduced sum.
Thus the extra information is relevant to optimal prediction.

\subsection{Further exact prediction errors}
For each odd prime dividing a local derived order, the participating quadratic bases are distinct in every row. The rank calculation gives the following data.
Here $r$ counts independent quadratic signs, $b$ is the rank of the
exterior products of Section 8, and $b_0$ is the sum of the local
dimensions modulo fourth powers. The last column gives the number of
distinct normalized polynomial factor patterns used in the computation.
\[
\begin{array}{c|r|r|r|r|r}
 m&\text{retained fields}&r&b&b_0&\text{patterns}\\\hline
11&5&9&4&4&18\\
13&9&12&7&7&95\\
17&16&16&9&10&1198\\
19&22&20&15&15&3505\\
21&22&22&12&12&54506\\
22&19&22&9&9&33752\\
26&25&26&11&11&413052\\
30&27&31&15&15&693048
\end{array}
\]
When $b=b_0$ the product conclusion follows by the finite abelian
surjectivity test of Section 7, with the exterior products computing
the image of all commutators on the binary quotient.

\paragraph{Computation.}
%The script \texttt{SquarefreeErrors.py} requires Python 3.10 or
%later and SymPy. Run it with assertions enabled.
The computations were performed using independent
implementations in Magma and Python, with exact
integer and rational arithmetic.
For each retained field, the quadratic signs
determine a local histogram, which is constant
in the inert case.
 Arguments are space-separated parameters. It uses exact integers. For each
field, binary signs give a local histogram, constant in the inert
case. Subtracting the smallest exponent and dividing coefficients
by their gcd does not change the normalized maximum after multiplication.
A distinct prime labels each resulting nonconstant polynomial.
The product of labels encodes a multiset by unique factorization.
Summing out each binary sign in turn preserves multiplicities.
Using a spanning set of sign coordinates with redundant variables
simply repeats every compatible assignment equally often.
Finally products are evaluated at a power of 256 larger than the
total number of lifts, so the digits are the exact coefficients
without carry. The quantity needed here is the
\emph{largest coefficient}. We divide it by the coefficient sum
before averaging with multiplicities.

\paragraph{Results.}
\begin{center}\scriptsize
\begin{tabular}{r|c|r|r}
$m$&$\omega(m)$&$\epsilon_m$&decimal\\\hline
11&1&$2119/6144$&0.344889\\
13&1&$1169825/2359296$&0.495836\\
14&2&$6639923/14680064$&0.452309\\
15&2&$523461083963/849346560000$&0.616310\\
17&1&$14960314303/24461180928$&0.611594\\
19&1&$16947959873779/25048249270272$&0.676613\\
21&2&$1542687418967365959571/2209255585637990400000$&0.698284\\
22&2&$149097788007903007499/296005728856965120000$&0.503699\\
26&2&$79360888779573548562281/117944791531926847488000$&0.672865\\
30&3&$606861843962683358860791480357437/1158436774581752660268159829278720$&0.523863\\
\end{tabular}
\end{center}
The rows for 14 and 15 repeat Theorem~J for comparison. The table contains every squarefree integer between 11 and 22. In that interval the mean errors are $0.5322$ for the four primes and $0.5677$ for the four semiprimes, to four decimal places. The comparison does not control for size. In particular $\epsilon_{19}>\epsilon_{30}$ although $\omega(19)<\omega(30)$.

\section{Checks and scope}\label{sec:checks}
The separate Python script enumerates reduced forms and representations directly. The last column gives the exact errors from Sections~5--7.
\begin{center}
\begin{tabular}{r|r|c|c|c}
$m$&$|\T_m|$&$\mathbb E C_m$&selected $D$&full error\\\hline
1&0&0&---&0\\
2&2&1&---&0\\
3&5&$5/2$&---&0\\
5&12&6&---&0\\
6&7&$7/2$&$-119$&$151/512$\\
7&19&$19/2$&$-171$&$1/8$\\
10&14&$15/2$&$-399$&$10105/28672$\\
14&22&$23/2$&$-759$&$6639923/14680064$\\
15&27&$31/2$&$-899$&$523461083963/849346560000$
\end{tabular}
\end{center}
The exterior-product test of Section~\ref{sec:dep} gives
binary ranks $1,4,5,6$ at $m=6,10,14,15$ respectively, agreeing
with the fixed-prime test. The tests share the same local order data.

The computations underlying Theorem~J were independently
reproduced in Magma and Python using exact integer and
rational arithmetic. For each of the four parameters
$m=6,10,14,15$, both implementations yielded identical
commutator certificate ranks, abelian ranks, group
cardinalities and optimal prediction errors.

In particular, the fixed-prime certificates gave binary
ranks $1,4,5,6$, respectively, in agreement with the
exterior-product calculations. The corresponding
reduced finite group models have cardinalities
\[
 38400,\quad 61931520,\quad
 1783627776000,\quad 142690222080000.
\]
The computation for $m=6$ also recovers the optimal
prediction error obtained independently in
Section~\ref{sec:six}.

For $m=3$, the explicit congruence criterion was verified in Magma for all $5128$ primes satisfying $13\leq q\leq 50000$, thereby covering all $\varphi(3080)=960$ reduced residue classes modulo $3080$. An independent Python implementation, based on direct enumeration of representations by the associated primitive positive definite binary quadratic forms, extended this verification to all $78493$ primes satisfying $13\leq q\leq 10^6$.

For $m=6$, an exhaustive enumeration of the $307200$ elements of the finite group model confirmed all $37$ coefficients of the distribution polynomial. The numbers of errors arising from optimal prediction of the full correction and its parity were respectively $90600$ and $51200$, yielding the exact densities
\[
\frac{90600}{307200}=\frac{151}{512},
\qquad
\frac{51200}{307200}=\frac16.
\]

An independent check at $m=17$ finds the repeated classes from
the roots $b\bmod 34$ of $b^2\equiv D\pmod{68}$. It uses
coprime leading coefficients obtained by changes of variables
and convolves the local histograms directly on all $65536$
assignments. This gives both success counts in Section~8.3.

We used Lean~4.10.0 to verify the finite optimization argument in
Theorem~H and the enumeration of the model at $m=6$. The latter
uses \texttt{native\_decide} and assumes the class-field identifications.

\section{Concluding remarks}
Theorem~I classifies exact congruence determination. When it fails,
Theorem~H measures the information that congruences retain. The case
$m=17$ shows that the compositum can provide strictly more information
than the separate genus fields. The comparison depends on conditioning
before taking the maximum.

For a coset $B$ of $G'$ write $p_B(j)$ for the fraction of lifts
with $X=j$. Choose $B$ uniformly and then choose two elements of $B$
independently and uniformly. The probability of equal corrections is
\[
 \kappa_m=\frac{1}{[G:G']}\sum_B\sum_j p_B(j)^2
 =\frac{\#\{(x,u)\in G\times G':X(x)=X(xu)\}}{|G|\,|G'|}.
\]
Indeed, given $x$, multiplication by uniform $u\in G'$ gives a
uniform second element of its coset. If $M_B=\max_j p_B(j)$,
then $M_B^2\le\sum_j p_B(j)^2\le M_B$. Averaging and applying
Cauchy--Schwarz and Theorem~H gives
\[
 (1-\epsilon_m)^2\le\kappa_m\le1-\epsilon_m.
\]
For $m=6,10,14,15$, summing the squares of the coefficients of
$P_b$ over all $b$ and dividing by $2^r N^2$ gives, respectively,
$\kappa_m\approx0.59885,0.52502,0.40717,0.26751$.
Predictable translations do not affect these sums of squares.
The behaviour of the two quantities in growing squarefree degree
will be studied separately.

\section*{Data, code, and formal verification availability}
The finite counts use exact arithmetic.
%The extended calculations
%in Section~\ref{sec:dep} use \texttt{SquarefreeErrors.py} with Python
%3.10 or later and SymPy. 
%The independent check \texttt{Independent17.py}
%uses only the Python standard library. Run both with assertions enabled.
%%
The computations were performed using independent
implementations in Magma and Python, with exact
integer and rational arithmetic.
%For each retained field, the quadratic signs
%determine a local histogram, which is constant
%in the inert case.
%%

%The Magma comparison reported above concerns Theorem~J.
 The accompanying Magma, Python, and Lean~4.10.0 source codes are available from the author upon request.

\end{document}